\documentclass[final,3p,times,number]{elsarticle}

\usepackage{amsmath,amsthm,mathtools,courier,microtype}

\usepackage{xcolor}
\usepackage{hyperref}
\hypersetup{
  colorlinks=true,
  linkcolor=blue,
  citecolor=blue,
  urlcolor=black,
  pdftitle={Global well-posedness and a spectral criterion for regularity of
stochastic reaction--diffusion equations with polynomial drift and
multiplicative noise},
  pdfauthor={Jitendra Nath Naik, Aman Kumar, and Lok Pati Tripathi}
}

\newcommand{\E}{\mathbb E}
\newcommand{\PP}{\mathbb P}
\newcommand{\R}{\mathbb R}
\newcommand{\N}{\mathbb N}
\newcommand{\ind}{\mathbf 1}
\newcommand{\D}{\mathcal O}
\newcommand{\HS}{\mathrm{HS}}
\newcommand{\V}{\dot H}
\newcommand{\F}{\mathcal F}
\newcommand{\norm}[1]{\lVert #1\rVert}

\newcommand{\ip}[2]{\langle #1,#2\rangle}
\newcommand{\dd}{\,\mathrm d}
\newcommand{\step}[1]{\par\smallskip\noindent\textbf{#1.}\enspace}

\newtheorem{theorem}{Theorem}
\theoremstyle{definition}
\newtheorem{assumption}{Assumption}
\theoremstyle{remark}
\newtheorem*{remark}{Remark}

\journal{Applied Mathematics Letters}

\allowdisplaybreaks[1]
\AtBeginDocument{%
  \setlength{\abovedisplayskip}{5pt plus 2pt minus 2pt}%
  \setlength{\belowdisplayskip}{5pt plus 2pt minus 2pt}%
  \setlength{\abovedisplayshortskip}{1pt plus 1pt}%
  \setlength{\belowdisplayshortskip}{4pt plus 1pt minus 1pt}}
\begin{document}
\begin{frontmatter}
\title{Global well-posedness and a spectral criterion for regularity of
stochastic reaction--diffusion equations with polynomial drift and
multiplicative noise}

\author{Jitendra Nath Naik}
\ead{jitendra20232201@iitgoa.ac.in}
\author{Aman Kumar}
\ead{aman24232202@iitgoa.ac.in}
\author{Lok Pati Tripathi\corref{cor}}
\ead{lokpati@iitgoa.ac.in}
\cortext[cor]{Corresponding author}
\affiliation{organization={School of Mathematics and Computer Science, Indian Institute of Technology Goa},
  city={Goa}, postcode={403401}, country={India}}

\begin{abstract}
We prove global well-posedness for stochastic reaction--diffusion equations with dissipative polynomial drift of odd degree $k\ge3$ and globally Lipschitz multiplicative noise in dimensions one and two. We assume only that the initial datum $X_0$ has finite moments of all orders in $L^{2k}(\mathcal{O})$. 
If the diffusion has linear growth in $\dot{H}^{\beta-1}$, $1\le\beta<2$, we show that $t\mapsto X(t)-e^{-tA}X_0$ belongs to $L^2(0,T;L^m(\Omega;\dot{H}^{\beta}))$ for $2\le m<\infty$. We characterize membership of $X$ in this space by a necessary and sufficient dyadic spectral condition on $X_0$. For the Dirichlet Laplacian on $(0,1)$ and each fixed $\beta$, a single random datum bounded in $L^{2k}(\mathcal{O})\cap\dot{H}^{\beta-1}$ violates this condition for every $2<m<\infty$, although $X\in L^m(\Omega;L^2(0,T;\dot{H}^{\beta}))$. We also establish spatial and temporal regularity estimates
with sharp time weights.
\end{abstract}

\end{frontmatter}

\section{Introduction}

For semilinear stochastic evolution equations with multiplicative
noise, Cerrai \cite{Cer} and Marinelli \cite{Mar} establish global
well-posedness for dissipative drifts of polynomial growth.
Kruse and Larsson \cite{KL} prove optimal regularity for
globally Lipschitz coefficients with initial data of matching
Sobolev regularity, while the numerical error estimates in
\cite{LQ,BP,ZZZC} for equations with polynomial drifts assume
at least $H^1$ initial regularity.
For the three-dimensional stochastic Allen--Cahn equation with
bounded deterministic initial data, Zhou and Li
\cite[Theorem~3.1]{ZL} obtain regularity estimates for the
remainder after subtracting the initial heat flow.
Related global well-posedness results are obtained in \cite{AV}
for transport noise and in \cite[Theorem~3.5]{WW} for additive
noise with rough random initial data.

For dissipative polynomial drift of odd degree $k\ge3$ and globally
Lipschitz multiplicative noise, we prove global well-posedness and obtain a sharp time-weighted estimate for temporal increments,
assuming only that $X_0$ has finite moments of all orders in $L^{2k}(\mathcal{O})$.
Under the diffusion bound \eqref{diff}, only the initial heat flow can
prevent $X$ from belonging to $L^2(0,T;L^m(\Omega;\dot H^\beta))$,
$1\le\beta<2$, $2\le m<\infty$.
At the critical initial regularity $\dot H^{\beta-1}$,
the sharp spatial bound of order $t^{-1/2}$
alone does not imply square integrability in time.
Our necessary and sufficient dyadic spectral criterion
on $X_0$ holds automatically for deterministic data
at this regularity and, when $m=2$,
for $X_0\in L^2(\Omega;\dot H^{\beta-1})$.
For $m>2$, it can fail even for random data essentially bounded in $L^{2k}(\mathcal{O})\cap\dot H^{\beta-1}$,
showing that interchanging the time and probability norms
can affect integrability.
Even when the criterion fails, the unweighted estimate for the
remainder allows the initial heat flow to be treated separately
in finite element error analysis.

Let $T>0$ and let $\D\subset\R^d$, $d\in\{1,2\}$,
be a bounded convex polytope.
Set $H=L^2(\D)$, $V=H^1_0(\D)$ and let
$A=-\nabla\cdot(a\nabla)+c$ be the positive
self-adjoint Dirichlet operator with
symmetric uniformly elliptic
$a\in C^1(\overline\D;\R^{d\times d})$
and $0\le c\in L^\infty(\D)$.
Write $S(t)=e^{-tA}$.
For $s\ge0$, set
$\V^s=\mathcal D(A^{s/2})$ with norm
$\norm{\cdot}_{\V^s}=\norm{A^{s/2}\cdot}_H$
and $\V^{-s}=(\V^s)'$ with pivot $H$
(cf.~\cite[Section~2]{KL}).
In particular, $\V^1=V$ and $\V^{-1}=V^*$.
We study
\begin{equation}\label{spde}
\mathrm dX+AX\dd t=F(X)\dd t+G(X)\dd W,\qquad X(0)=X_0 .
\end{equation}
On a filtered probability space $(\Omega,\F,(\F_t)_{0\le t\le T},\PP)$ satisfying the usual conditions, let $W$ be a cylindrical $Q$-Wiener process on a separable Hilbert space $U$ relative to this filtration, with $Q$ bounded, self-adjoint and nonnegative. Give $U_0=Q^{1/2}U$ the inner product $\ip uv_{U_0}=\ip{Q^{-1/2}u}{Q^{-1/2}v}_U$, using the pseudoinverse. For Hilbert--Schmidt maps into a Hilbert space $B$,
$\norm\Phi_{\HS(U_0,B)}=\norm{\Phi Q^{1/2}}_{\HS(U,B)}$ \cite[Sections 2.3 and 2.5]{LR}. Since $\E|W(t)u|^2=t\norm{Q^{1/2}u}_U^2$ and $Q^{1/2}U$ is dense in $U_*=(\ker Q)^\perp$, the rule $\widehat W(t)(Q^{1/2}u)=W(t)u$ extends by continuity to a standard cylindrical Wiener process on $U_*$. For $\widehat\Phi=(\Phi Q^{1/2})|_{U_*}$ we have $\norm{\widehat\Phi}_{\HS(U_*,B)}=\norm\Phi_{\HS(U_0,B)}$. For predictable square-integrable $\Phi$, expansion in an orthonormal basis of $U_*$ and its $Q^{1/2}$-image in $U_0$ gives
\(
 \int_0^t\Phi(u)\dd W(u)=\int_0^t\widehat\Phi(u)\dd\widehat W(u).
\)
This reduction allows us to apply the results of \cite[Chapters 4 and 6]{LR}, which are stated for $Q=I$.

For an integer $q\ge2$, set $k=2q-1$, $r=2k=4q-2$, $E=L^r(\D)$ and $r'=r/(r-1)$. We assume that the Borel map $F:E\to H$ satisfies, for all $u,v\in E$,
\begin{align}
\ip{u^k}{F(u+v)-F(v)}&\le-c_1\norm u_E^{2k}+C(1+\norm v_E^{2k}),\quad c_1>0,\label{dis}\\
\ip{u-v}{F(u)-F(v)}&\le L\norm{u-v}_H^2,\qquad \norm{F(u)}_H\le C(1+\norm u_E^k),\label{os}\\
\norm{F(u)-F(v)}_{L^{r'}(\mathcal{O})}&\le C(1+\norm u_E^{k-1}+\norm v_E^{k-1})\norm{u-v}_H .\label{loc}
\end{align}

For example, take $F(v)(x)=f(v(x))$ with $f(z)=-bz^k+P(z)+\ell(z)$,
where $b>0$, $P$ is a polynomial of degree less than $k$ and $\ell:\R\to\R$ is globally Lipschitz
(e.g., $\ell(z)=|z|$).
Polynomial expansion, Lipschitz continuity of $\ell$ and Young's inequality give \eqref{dis}.
The polynomial part has derivative bounded above, so $f$ is one-sided Lipschitz.
Its growth bound $|f(z)|\le C(1+|z|^k)$ gives the second estimate in \eqref{os}.
H\"older's inequality gives \eqref{loc} since $1/r'=(k-1)/r+1/2$.

\section{Main estimates}

\begin{assumption}[Initial data]\label{ass:init}
\textup{(i)} $X_0$ is $\F_0$-measurable and $X_0\in L^m(\Omega;E)$ for every $1\le m<\infty$.
\par\textup{(ii)} For regularity, fix $\mu\in[0,2]$ and assume also $X_0\in L^m(\Omega;\V^\mu)$ for every $1\le m<\infty$.
\end{assumption}

\begin{assumption}[Diffusion]\label{ass:diff}
\textup{(i)} $G:H\to\HS(U_0,H)$ is globally Lipschitz, hence of linear growth.
\par\textup{(ii)} For $1\le\beta<2$ set $\sigma=\beta-1$ and assume
\begin{equation}\label{diff}
\norm{G(w)}_{\HS(U_0,\V^\sigma)}\le C(1+\norm w_{\V^\sigma}),\qquad w\in\V^\sigma .
\end{equation}
\end{assumption}

For example, on $\D=(0,1)^d$ take $A=-\Delta_D$, $U=H$, $Q=A^{-\kappa}$ and
$G(w)\psi=g(w)\psi$ for $\psi\in U_0$, where $g:\R\to\R$ is globally Lipschitz.
Assume $0\le\sigma<1$ and $2\kappa>d+2\sigma$.
The normalized sine modes $\varphi_j$, $j\in\N^d$, have eigenvalues
$\pi^2|j|^2$ and satisfy $\norm{\varphi_j}_\infty\le C$ and
$\norm{\nabla\varphi_j}_\infty\le C|j|$.
The orthonormal basis $\psi_j=(\pi|j|)^{-\kappa}\varphi_j$ of $U_0$
satisfies $\sum_j\norm{\psi_j}_\infty^2<\infty$ since $2\kappa>d$,
so $U_0\hookrightarrow L^\infty(\mathcal{O})$ by Cauchy--Schwarz.
Applying $\sum_j\norm{h\psi_j}_H^2\le C\norm h_H^2$ to $h=g(w)$ and $h=g(w)-g(v)$ proves Assumption~\ref{ass:diff}(i) by Lipschitz continuity
of $g$, and also gives \eqref{diff} for $\sigma=0$.

For $t>0$ and $w\in H$, set
$\mathcal K(t,w)=\inf_{v\in V}(\norm{w-v}_H+t\norm v_V)$. Since $V=\mathcal{D}(A^{1/2})$, real interpolation \cite[Definitions~1.1--1.2 and Theorem~4.36]{Lun} gives, for $0<\sigma<1$,
\[
 \V^\sigma=(H,V)_{\sigma,2},\qquad
 \norm w_{\V^\sigma}^2\asymp
 \int_0^\infty t^{-1-2\sigma}\mathcal K(t,w)^2\dd t.
\]
Multiplication by $\varphi_j$ has norm $O(1)$ on $H$ and $O(|j|)$ on $V$, hence $O(|j|^\sigma)$ on $\V^\sigma$ by \cite[Theorem~1.6]{Lun}. Set $\tilde g=g-g(0)$. Since $\tilde g(0)=0$, the Sobolev chain rule gives
$\tilde g(v)\in V$ and $\norm{\tilde g(v)}_V\le C\norm v_V$ for $v\in V$. Evaluating the infimum for $\mathcal K(t,\tilde g(w))$ at $\tilde g(v)$ for each $v\in V$ and using Lipschitz continuity yields $\mathcal K(t,\tilde g(w))\le C\mathcal K(t,w)$, so $\norm{\tilde g(w)}_{\V^\sigma}\le C\norm w_{\V^\sigma}$. Since $\norm{\varphi_j}_{\V^\sigma}=(\pi|j|)^\sigma$, adding back $g(0)\varphi_j$
gives $\norm{g(w)\varphi_j}_{\V^\sigma}\le C|j|^\sigma(1+\norm w_{\V^\sigma})$
for $w\in\V^\sigma$.
Summing $\norm{G(w)\psi_j}_{\V^\sigma}^2$ over $j$ proves \eqref{diff} since
$\sum_j |j|^{-2\kappa+2\sigma}<\infty$.

Write $\norm Z_{m;B}=\norm Z_{L^m(\Omega;B)}$ and $x^+=\max\{x,0\}$.
Equip $\mathcal{C}_B=\mathcal{C}([0,T];B)$ with the supremum norm.
For $2\le m<\infty$, set $\gamma=d(1/2-1/r)=d(q-1)/(2q-1)<1$
and $K_m=1+\norm{X_0}_{mk^2;E}^{k^2}$. Throughout, $C$ denotes a generic constant that may depend on $T$, the exponents,
the domain and the coefficient bounds. It is independent of $X_0$ and the cutoff
radius $R$. Constants denoted by $C_R$ may also depend on $R$.

We use continuous $E$-valued versions of the convolutions. Uniqueness is up to indistinguishability among adapted $E$-continuous solutions, with stochastic integrals defined locally and no moment restriction on competitors.

\begin{theorem}\label{global}
Under \eqref{dis}--\eqref{loc} and Assumptions~\ref{ass:init}(i) and~\ref{ass:diff}(i), \eqref{spde} admits a unique adapted $E$-continuous mild solution
\begin{equation}\label{mild}
X(t)=S(t)X_0+\int_0^tS(t-u)F(X(u))\dd u+\int_0^t S(t-u)G(X(u))\dd W(u).
\end{equation}
It belongs to $L^2(\Omega\times(0,T);V)$ and solves \eqref{spde} in $V^*$. Given a second datum $\widetilde X_0$ satisfying Assumption~\ref{ass:init}(i), let $\widetilde X$ solve the same equation driven by the same $W$. For $2\le m<\infty$,
\begin{align}
 \norm X_{m;\mathcal{C}_H}&\le C(1+\norm{X_0}_{m;H}),\label{Hbound}\\
 \norm{X-\widetilde X}_{m;\mathcal{C}_H}&\le C\norm{X_0-\widetilde X_0}_{m;H},\label{stable}\\
 \norm X_{m;\mathcal{C}_E}+\sup_{t\le T}\norm{F(X(t))}_{m;H}&\le C K_m .\label{mom}
\end{align}
\end{theorem}

\begin{theorem}\label{reg}
Fix $1\le\beta<2$, $\sigma=\beta-1$ and $2\le m<\infty$.
Suppose \eqref{dis}--\eqref{loc} and Assumptions~\ref{ass:init} and~\ref{ass:diff} hold.
Set $\mathcal R(t)=X(t)-S(t)X_0$ and $D_\nu=\norm{X_0}_{m;\V^{\min\{\nu,\mu\}}}$. For $0<s\le t\le T$,
\begin{align}
\norm{\mathcal R(t)}_{m;\V^\beta}+\norm{G(X(t))}_{m;\HS(U_0,\V^\sigma)}
&\le C\big(K_m+t^{-(\sigma-\mu)^+/2}D_\sigma\big),\label{rem}\\
\norm{X(t)}_{m;\V^\beta}
&\le C\big(K_m+t^{-(\beta-\mu)^+/2}D_\beta\big).\label{spat}
\end{align}
Even without Assumption~\ref{ass:diff}(ii), we have
\begin{equation}\label{inc}
\norm{X(t)-X(s)}_{m;H}\le C(t-s)^{1/2}\big(K_m+s^{-(1-\mu)^+/2}D_1\big).
\end{equation}
Under Assumptions~\ref{ass:diff}(i) and~(ii), $\mathcal R\in L^2(0,T;L^m(\Omega;\V^\beta))$ for every $\mu\in[0,2]$. With $P_j=\ind_{[2^j,2^{j+1})}(A)$, $j\in\mathbb Z$, we have
\begin{equation}\label{crit}
 X\in L^2(0,T;L^m(\Omega;\V^\beta))
 \quad\Longleftrightarrow\quad
 \sum_j2^{j\sigma}\norm{P_jX_0}_{m;H}^2<\infty .
\end{equation}
The series converges if $\mu>\sigma$.
At $\mu=\sigma$, $X\in L^m(\Omega;L^2(0,T;\V^\beta))$ and the series converges if $m=2$ or $X_0$ is deterministic. For $A=-\Delta_D$ on $(0,1)$ and each fixed $\beta$, there exists
a single random datum in $L^\infty(\Omega;E\cap\V^\sigma)$ for which
the series in \eqref{crit} diverges for every $m>2$.
\end{theorem}
At $\mu=\sigma$, set
$a_j=2^{j\sigma/2}\norm{P_jX_0}_H$.
Minkowski's inequality in $L^{m/2}(\Omega)$ gives
$\norm{(a_j)}_{L^m(\Omega;\ell^2)}
\le\norm{(a_j)}_{\ell^2(L^m(\Omega))}$,
with equality for $m=2$ or deterministic $X_0$.
The left-hand side is equivalent to
$\norm{X_0}_{m;\V^\sigma}$ by spectral calculus,
and the right-hand side is the square root of the
series in \eqref{crit}.
For related semigroup and spectral characterizations
of interpolation spaces, see \cite{Lun,KW}.

\step{Analytic estimates}
The Dirichlet form gives $\V^1=V$ with $\norm v_V=\norm{A^{1/2}v}_H$. Compactness of $V\hookrightarrow H$ gives compactness of $A^{-1}$. The sub-Markovian semigroup $S$ acts on $L^p(\D)$ ($1<p<\infty$) by strongly continuous contractions. Interpolating zero extension on $H$ and $V$, then using Sobolev embedding with $1/r=1/2-\gamma/d$, gives $\V^\gamma\hookrightarrow E$, hence $L^{r'}(\mathcal{O})\hookrightarrow\V^{-\gamma}$ by duality. For $a_0\ge0$, $0\le b_0\le1$, $t>0$ and $v\in H$, spectral calculus gives (cf.~\cite[Lemma~3.2]{KL})
\begin{equation}\label{sem}
\norm{A^{a_0}S(t)}_{\mathcal L(H)}\le Ct^{-a_0},\quad
\norm{(I-S(t))A^{-b_0}}_{\mathcal L(H)}\le Ct^{b_0},\quad
\int_0^t\norm{A^{1/2}S(u)v}_H^2\dd u\le\tfrac12\norm v_H^2.
\end{equation}

\section{Proof of Theorem~\ref{global}}

\step{Continuity of stochastic convolutions}
Let $m>2/(1-\gamma)$ and let $\Phi$ be predictable with
$M=\sup_{u\le T}\norm{\Phi(u)}_{m;\HS(U_0,H)}<\infty$.
Choose $1/m+\gamma/2<\alpha<1/2$ and set
\[
W_\Phi(t)=\int_0^t S(t-u)\Phi(u)\dd W(u),\qquad
Y_\alpha(s)=\int_0^s(s-u)^{-\alpha}S(s-u)\Phi(u)\dd W(u).
\]
Since $S$ is contractive on $H$ and $\norm{\widehat\Phi(u)}_{\HS(U_*,H)}=\norm{\Phi(u)}_{\HS(U_0,H)}$, we have $S(t-u)\widehat\Phi(u)\in\HS(U_*,H)$ for $0\le u<t\le T$ and
\[
J(s)=\int_0^s(s-u)^{-2\alpha}\E\norm{S(s-u)\widehat\Phi(u)}_{\HS(U_*,H)}^2\dd u
\le M^2 s^{1-2\alpha}/(1-2\alpha).
\]
Thus $\int_0^t(t-s)^{\alpha-1}J(s)^{1/2}\dd s<\infty$.
Applied to $(\widehat W,\widehat\Phi)$ in $H$, \cite[Theorem~6.3.2]{LR}
gives a jointly measurable version of $Y_\alpha$ and
\[
W_\Phi(t)=\frac{\sin(\pi\alpha)}{\pi}
\int_0^t(t-s)^{\alpha-1}S(t-s)Y_\alpha(s)\dd s .
\]
For fixed $s$, the Burkholder--Davis--Gundy (BDG) inequality
\cite[Theorem~4.36]{DPZ} and Minkowski's integral inequality in $L^{m/2}(\Omega)$ give
$\norm{Y_\alpha(s)}_{m;H}^2\le CM^2\int_0^s v^{-2\alpha}\dd v$
(see also \cite[Theorem~4.37]{DPZ}). Hence $\norm{Y_\alpha}_{m;L^m(0,T;H)}\le CM$ by Tonelli.
By \eqref{sem}, $\norm{S(v)}_{\mathcal L(H,\V^\gamma)}\le Cv^{-\gamma/2}$
for $v>0$. Applying \cite[Proposition~5.9]{DPZ} pathwise with
$(p,E_2,E_1)=(m,H,\V^\gamma)$ and smoothing exponent $\gamma/2$
gives a continuous $\V^\gamma$-valued version of $W_\Phi$. Since $\V^\gamma\hookrightarrow E$,
\begin{equation}\label{fact}
\norm{W_\Phi}_{m;\mathcal{C}_E}\le C\norm{Y_\alpha}_{m;L^m(0,T;H)}\le CM .
\end{equation}

\step{Radial truncation}
Fix $m>2/(1-\gamma)$ and $R\in\N$. Set $F_R=F\circ\pi_R$, where
$\pi_Rx=x\min\{1,R/\norm x_E\}$ for $x\ne0$ and $\pi_R0=0$.
By \eqref{sem}, $\norm{S(v)}_{\mathcal L(\V^{-\gamma},\V^\gamma)}\le Cv^{-\gamma}$ for $v>0$.
Since $\pi_R$ is $2$-Lipschitz on $E$, this bound, \eqref{os}--\eqref{loc} and the embeddings above yield
\[
\norm{F_R(x)}_H\le C_R,\qquad
\norm{S(v)(F_R(x)-F_R(y))}_E\le C_Rv^{-\gamma}\norm{x-y}_E .
\]
Equip the closed subspace $\mathcal X_m$ of adapted maps in
$\mathcal{C}([0,T];L^m(\Omega;E))$ with the equivalent norm
$\norm X_\lambda=\sup_{t\le T}e^{-\lambda t}\norm{X(t)}_{m;E}$, $\lambda>0$.
Adaptedness and stochastic continuity give predictable $E$-valued versions
\cite[Proposition~3.7(ii)]{DPZ}, unique $\dd u\otimes\PP$-a.e.\ by Fubini.
Let $\mathcal J_R X$ be the right-hand side of \eqref{mild} with $F_R$ in place of $F$.
For the drift, apply \cite[Proposition~5.9]{DPZ} pathwise
from $L^2(0,T;H)$ to $\mathcal{C}_{\V^\gamma}\hookrightarrow \mathcal{C}_E$ with $\alpha=1>1/2+\gamma/2$.
By strong continuity of $S$ on $E$ and \eqref{fact} for $G(X)$,
$\mathcal J_R X$ has an adapted version in $L^m(\Omega;\mathcal{C}_E)$, hence lies in $\mathcal X_m$.
For $X,Y\in\mathcal X_m$ and fixed $t$, apply \cite[Theorem~4.37]{DPZ} to the stochastic difference in
$\V^\gamma$ and use $\V^\gamma\hookrightarrow E$. By \eqref{sem}, Lipschitz continuity
of $G$ and $E\hookrightarrow H$, $\norm{S(v)(G(x)-G(y))}_{\HS(U_0,\V^\gamma)}
\le Cv^{-\gamma/2}\norm{x-y}_E$. Minkowski's inequality for the drift then gives
$\norm{\mathcal J_R X-\mathcal J_R Y}_\lambda\le\kappa_R(\lambda)\norm{X-Y}_\lambda$, where
\[
 \kappa_R(\lambda)=C_R\int_0^T e^{-\lambda v}v^{-\gamma}\dd v+
 C\left(\int_0^T e^{-2\lambda v}v^{-\gamma}\dd v\right)^{1/2}
 \longrightarrow0\quad(\lambda\to\infty).
\]
For large $\lambda$, $\mathcal J_R$ is a contraction.
Its unique fixed point $X_R$ has an adapted version in $L^m(\Omega;\mathcal{C}_E)$.
For $m_2>m_1>2/(1-\gamma)$, $\mathcal X_{m_2}\subset\mathcal X_{m_1}$,
so uniqueness in $\mathcal X_{m_1}$ and path continuity give indistinguishable versions.
Hence $X_R\in L^p(\Omega;\mathcal{C}_E)$ for every $1\le p<\infty$.

\step{Consistency and uniqueness}
Let $\tau_R=\inf\{t\in[0,T]:\norm{X_R(t)}_E\ge R\}\wedge T$, with $\inf\varnothing=\infty$.
For $R'>R$ set $D(t)=\ind_{\{t\le\tau_R\}}(X_R(t)-X_{R'}(t))$,
$\Delta F_{R'}=F_{R'}(X_R)-F_{R'}(X_{R'})$,
$\Delta G=G(X_R)-G(X_{R'})$.
On $(0,\tau_R]$, $\norm{X_R(u)}_E\le R$, so $F_R(X_R)=F_{R'}(X_R)$.
For fixed $t$, \cite[Lemma~2.3.9]{LR} gives
\[
 D(t)=\ind_{\{t\le\tau_R\}}\left(
 \int_0^t\chi_R(u)S(t-u)\Delta F_{R'}(u)\dd u+
 \int_0^t\chi_R(u)S(t-u)\Delta G(u)\dd W(u)\right)
 \quad\text{a.s.}
\]
Here $\chi_R=\ind_{(0,\tau_R]}$ is predictable and $t$ in $S(t-u)$ remains deterministic.
For $u>0$, $\chi_R(u)(X_R(u)-X_{R'}(u))=D(u)$. Dropping the outer indicator in the estimate gives
$d_\lambda:=\sup_{t\le T}e^{-\lambda t}\norm{D(t)}_{m;E}
\le\kappa_{R'}(\lambda)d_\lambda$.
Since $X_R,X_{R'}\in L^m(\Omega;\mathcal{C}_E)$,
$d_\lambda<\infty$ without requiring continuity of $D$.
Thus $d_\lambda=0$ for large $\lambda$. Equality at rational times and path continuity yield
agreement through $\tau_R$ and $\tau_R\le\tau_{R'}$ a.s.\ for all integers $R<R'$.

Let $X^{(1)},X^{(2)}$ be adapted $E$-continuous mild solutions with the same $X_0$ and $W$.
Set $\sigma_R=\inf\{t\in[0,T]:\max\{\norm{X^{(1)}(t)}_E,\norm{X^{(2)}(t)}_E\}\ge R\}\wedge T$.
Both drifts agree with $F_R$ on $(0,\sigma_R]$.
For $D_R(t)=\ind_{\{t\le\sigma_R\}}(X^{(1)}(t)-X^{(2)}(t))$ we have
$\sup_{t\le T}\norm{D_R(t)}_E\le 2R$ a.s., even at immediate exit since $D_R(0)=0$.
For fixed $t$, $\Psi_t(u)=S(t-u)(G(X^{(1)}(u))-G(X^{(2)}(u)))$
belongs to $L^2(0,t;\HS(U_0,H))$ a.s.\ by contractivity of $S$, path continuity
and Lipschitz continuity of $G$. Thus \cite[Remark~2.3.10(ii)]{LR} applies.
For $0<u<t$, $\norm{\ind_{(0,\sigma_R]}(u)\Psi_t(u)}_{\HS(U_0,\V^\gamma)}
\le C(t-u)^{-\gamma/2}\norm{D_R(u)}_E$.
The same argument with cutoff $R$ gives equality through $\sigma_R$.
Almost surely both paths are bounded, so $\sigma_R=T$ for all large integers $R$,
proving indistinguishability.

\step{The variational identity}
Set $Z=X_R$, $B=F_R(Z)$ and $\Phi=G(Z)$.
Since $Z$ is adapted and $E$-continuous and $F_R,G$ are Borel, $B,\Phi$ are progressive.
Boundedness of $F_R$, linear growth of $G$ and $Z\in L^2(\Omega;\mathcal{C}_E)$ give $(B,\Phi)\in L^2(\Omega\times(0,T);H\times\HS(U_0,H))$.
Apply It\^o's isometry to each eigenmode of $W_\Phi(t)$, multiply by the corresponding eigenvalue and sum.
Tonelli's theorem and \eqref{sem} give
\[
 \E\int_0^T\norm{W_\Phi(t)}_V^2\dd t
 =\E\int_0^T\int_u^T\norm{A^{1/2}S(t-u)\Phi(u)}_{\HS(U_0,H)}^2\dd t\dd u
 \le\tfrac12\E\int_0^T\norm{\Phi(u)}_{\HS(U_0,H)}^2\dd u .
\]
By \eqref{sem} for the initial term and Young's convolution inequality with kernel $v^{-1/2}$ for the drift, $Z\in L^2(\Omega\times(0,T);V)$.
Let $\Pi_n$ project orthogonally in $H$ onto the first $n$ eigenmodes of $A$.
Set $\bar Z=\lim_n\Pi_n Z$ in $V$ where the limit exists and zero elsewhere.
Then $\bar Z$ is progressive and equals $Z$ $\mathrm du\otimes\PP$-a.e.
The form operator $A:V\to V^*$ gives a progressive drift $-A\bar Z+B\in L^2(\Omega\times(0,T);V^*)$.
Testing the mild equation on each eigenvector and using an integrating factor gives
$Z(t)=X_0+\int_0^t(-A\bar Z+B)\dd u+\int_0^t\Phi\dd W$
in $V^*$ for all $t\in[0,T]$ a.s., by density in $V$ and continuity in $V^*$.
Since $\widehat\Phi$ is also progressive, \cite[Theorem~4.2.5]{LR} with exponent two and $(\widehat W,\widehat\Phi)$ gives It\^o's formula for $\norm Z_H^2$.

\step{Stopped moments}
Put $\xi(t)=1+\norm{Z(t\wedge\tau_R)}_H^2$ and $P=\xi^{m/2}$, $m\ge2$.
On $(0,\tau_R]$, $B=F_R(Z)=F(Z)$, so \eqref{os} with $v=0$ gives
$\ip{Z}{B}_H\le L\norm Z_H^2+\norm Z_H\norm{F(0)}_H\le C\xi$.
Thus, by linear growth of $G$, the drift of $\xi$ is at most $C\xi$ and
$\mathrm d[\xi]=4\chi_R\norm{\Phi^*Z}_{U_0}^2\dd t\le C\xi^2\dd t$.
Scalar It\^o's formula gives $P(t)\le P(0)+C\int_0^t P(u)\dd u+N(t)$
with $N$ a continuous local martingale, $N(0)=0$ and $\mathrm d[N]=\tfrac{m^2}{4}\xi^{m-2}\dd[\xi]\le CP^2\dd t$.
For each fixed $R$, $Z\in L^m(\Omega;\mathcal{C}_H)$, so $P_t^*=\sup_{v\le t}P(v)\in L^1(\Omega)$.
By \cite[Proposition~D.0.1(i)]{LR} and Young's inequality,
\[
\E\sup_{v\le t}|N(v)|\le C\E\left(P_t^*\int_0^tP(u)\dd u\right)^{1/2}
\le\tfrac12\E P_t^*+C\int_0^t\E P_u^*\dd u.
\]
Taking suprema and expectations in the bound for $P$ and absorbing gives $\E P_t^*\le 2\E P(0)+C\int_0^t\E P_u^*\dd u$.
Gr\"onwall's inequality yields $\norm{X_R(\cdot\wedge\tau_R)}_{m;\mathcal{C}_H}\le C(1+\norm{X_0}_{m;H})$.

\step{Control of the reaction}
Put $Z_R=S(\cdot)X_0+W_{\chi_R\Phi}$ and $Y=X_R-Z_R$.
By \eqref{fact}, contractivity of $S$ on $E$, linear growth of $G$ and the stopped estimate,
$\norm{Z_R}_{m;\mathcal{C}_E}\le C(1+\norm{X_0}_{m;E})$ for $m>2/(1-\gamma)$.
The stopping identity \cite[Lemma~2.3.9 and (2.13)]{LR}
at rational times and path continuity give
$Y=S*h$ on $[0,\tau_R]$ a.s., where $*$ denotes time convolution and
$h=F(X_R)\in L^\infty(0,\tau_R;H)$ by \eqref{os} and
$\norm{X_R}_E\le R$ on $(0,\tau_R]$.

Set $J(w)=\norm w_{L^{k+1}(\mathcal{O})}^{k+1}/(k+1)$.
Since $k$ is odd and $r=2k$,
$J'(w)=w^k\in H$ for $w\in E$. Contractivity of $S$ on $L^{k+1}(\D)$, convexity of $J$,
the semigroup property and self-adjointness
of $S$ give, for $0\le s<t\le\tau_R$,
\[
J(Y(t))-J(Y(s))
\le\ip{Y(t)^k}{Y(t)-S(t-s)Y(s)}
=\int_s^t\ip{S(t-u)Y(t)^k}{h(u)}\dd u .
\]
As $Y\in \mathcal{C}_E$ and $r=2k$, $Y^k\in \mathcal{C}_H$.
By strong continuity of $S$, the map $(u,t)\mapsto S(t-u)Y(t)^k$
is uniformly continuous on the compact triangle $0\le u\le t\le\tau_R$.
Summing over a partition of $[0,\tau_R]$ and letting the mesh tend to zero
therefore gives, since $Y(0)=0$,
$0\le J(Y(\tau_R))\le\int_0^{\tau_R}\ip{Y^k}{h}\dd u$. Splitting off $F(Z_R)$ from $h=F(Y+Z_R)$ and using $\norm{Y^k}_H=\norm Y_E^k$,
we obtain from \eqref{dis}--\eqref{os} and Young's inequality
$\ip{Y^k}{h}\le-\tfrac{c_1}{2}\norm Y_E^{2k}+C(1+\norm{Z_R}_E^{2k})$.
Integration and \eqref{os} yield
\[
 \int_0^{\tau_R}(\norm Y_E^{2k}+\norm h_H^2)\dd u
 \le C(1+\norm{Z_R}_{\mathcal{C}_E}^{2k}).
\]
Since $\gamma<1$, \eqref{sem}, $\V^\gamma\hookrightarrow E$ and Cauchy--Schwarz give
$\sup_{v\le\tau_R}\norm{Y(v)}_E\le C\norm h_{L^2(0,\tau_R;H)}$, hence
$\sup_{v\le\tau_R}\norm{X_R(v)}_E\le C(1+\norm{Z_R}_{\mathcal{C}_E}^k)$
uniformly in $R$, also when $\tau_R=0$.

\step{Removing the cutoff}
Fix $m\ge2$ and put
$M_R=\sup_{v\le\tau_R}\norm{X_R(v)}_E$.
Since $d\le2$, we have $2/(1-\gamma)\le2k<mk^2$.
The preceding estimate and the $Z_R$-bound
at exponent $mk^2$ yield, uniformly in $R$,
\[
 \norm{M_R}_{L^{mk}(\Omega)}
 \le C\bigl(1+\norm{Z_R}_{mk^2;\mathcal{C}_E}^k\bigr)
 \le C\bigl(1+\norm{X_0}_{mk^2;E}^k\bigr).
\]
By $E$-continuity and Markov's inequality,
$\PP(\tau_R<T)\le\PP(M_R\ge R)\le R^{-mk}\E M_R^{mk}\to0$. By consistency, $\tau_R$ is a.s.\ nondecreasing.
Hence, almost surely,
$\tau_R=T$ for all large integers $R$ and
$X_R(\cdot\wedge\tau_R)$ stabilizes in $\mathcal{C}_E$ to an adapted limit $X$ with $X=X_R$ on $[0,\tau_R]$ a.s.
Fatou's lemma gives \eqref{Hbound} with $m$ replaced by any $p\in[2,mk^2]$ and
$\norm X_{mk;\mathcal{C}_E}\le C(1+\norm{X_0}_{mk^2;E}^k)$.
By \eqref{os},
$\norm X_{m;\mathcal{C}_E}+\sup_{t\le T}\norm{F(X(t))}_{m;H}
\le C(1+\norm X_{mk;\mathcal{C}_E}^k)\le CK_m$, proving \eqref{mom}.

On $(0,\tau_R]$, $F(X)=F_R(X_R)$ and $G(X)=G(X_R)$.
For fixed $t$, the stopping identity \cite[Lemma~2.3.9 and (2.13)]{LR}
gives \eqref{mild} on $\{t\le\tau_R\}$, hence a.s.\ by taking the union over $R$.
The drift convolution is $E$-continuous by \eqref{mom} and the radial truncation
argument. For the noise, use \eqref{Hbound} and \eqref{fact} at exponent $mk^2$.
Equality at rational times thus gives \eqref{mild} for all $t$ a.s.
By \eqref{Hbound}, \eqref{mom} and linear growth of $G$, we can repeat the
variational argument with $Z=X$, $B=F(X)$ and $\Phi=G(X)$,
yielding $X\in L^2(\Omega\times(0,T);V)$ and \eqref{spde} in $V^*$.

\step{Stability}
For $Z=X-\widetilde X$ and $\eta\in(0,1]$, apply the variational and scalar It\^o formulas to $P_\eta=(\eta+\norm Z_H^2)^{m/2}$ as in the stopped-moments step, denoting its local martingale part by $N_\eta$.
By \eqref{os} and Lipschitz continuity of $G$, the drift is at most $CP_\eta$ and $\mathrm d[N_\eta]\le CP_\eta^2\dd t$, with $C$ independent of $\eta$.
Since \eqref{Hbound} gives $\E\sup_{t\le T}P_1(t)<\infty$, BDG, absorption and Gr\"onwall's inequality yield $\E\sup_{t\le T}P_\eta(t)\le C\E P_\eta(0)$.
Letting $\eta\downarrow0$ by dominated convergence proves \eqref{stable}.\hfill$\square$

\section{Proof of Theorem~\ref{reg}}

For $0\le j<1$, the BDG inequality, together with
\eqref{Hbound}, \eqref{mom}, \eqref{sem} and
Assumption~\ref{ass:diff}(i), yields
\[
\norm{\mathcal R(t)}_{m;\V^j}
\le CK_m\left(
\int_0^t v^{-j/2}\dd v+
\left[\int_0^t v^{-j}\dd v\right]^{1/2}
\right)
\le CK_m t^{(1-j)/2}.
\]
Taking $j=\sigma$ and using
$X(t)=S(t)X_0+\mathcal R(t)$, \eqref{sem} and
\eqref{diff} gives the diffusion bound in \eqref{rem}.
For fixed $t>0$, the measurable finite spectral projections
of $X(t)$ and $G(X(t))$ converge a.s.\ in $\V^\sigma$
and $\HS(U_0,\V^\sigma)$, respectively, yielding strong
measurability in these spaces.

Set $\rho=\min\{\mu,\sigma\}$ and choose $\sigma<\theta<1$.
For $0<u<t\le T$, put $h=t-u$.
By restarting \eqref{mild} at $u$, we write
$X(t)-X(u)$ as $(S(h)-I)X(u)$ plus the drift and
stochastic integrals over $[u,t]$.
By \eqref{Hbound}, \eqref{mom},
Assumption~\ref{ass:diff}(i) and BDG, the sum of their
$L^m(\Omega;H)$-norms is bounded by
$CK_m(h+\sqrt h)\le CK_m h^{\theta/2}$.
By \eqref{sem} and the preceding estimate with $j=\theta$,
$\norm{(S(h)-I)\mathcal R(u)}_{m;H}
\le Ch^{\theta/2}\norm{\mathcal R(u)}_{m;\V^\theta}
\le CK_m h^{\theta/2}u^{(1-\theta)/2}
\le CK_m h^{\theta/2}$.
Only the initial heat flow contributes a singular factor,
since
\[
\norm{(S(h)-I)S(u)X_0}_{m;H}
\le Ch^{\theta/2}
\norm{A^{(\theta-\rho)/2}S(u)}_{\mathcal L(H)}D_\sigma
\le Ch^{\theta/2}u^{-(\theta-\rho)/2}D_\sigma .
\]
Combining these estimates gives
\begin{equation}\label{base}
\norm{X(t)-X(u)}_{m;H}
\le Ch^{\theta/2}
\big(K_m+u^{-(\theta-\rho)/2}D_\sigma\big).
\end{equation}

\step{The stochastic convolution at order $\beta$}
Write $\Psi(u)=G(X(u))$ and let $\Pi_n$ denote the
orthogonal projection onto the span of the first $n$
eigenvectors of $A$.
Since $\beta<2$, \eqref{mom} and \eqref{sem} bound the
drift part of $\mathcal R(t)$ in $L^m(\Omega;\V^\beta)$ by
$CK_m\int_0^t(t-u)^{-\beta/2}\dd u\le CK_m$.
Adapting the proof of \cite[Lemma~3.4]{KL}, we apply BDG
to $A^{\beta/2}\Pi_n W_\Psi(t)$, using the boundedness
of $A^{\beta/2}\Pi_n$, to obtain
\[
\norm{A^{\beta/2}\Pi_n W_\Psi(t)}_{m;H}
\le C\left\|\left(
\int_0^t
\norm{A^{\beta/2}\Pi_n S(t-u)\Psi(u)}_{\HS(U_0,H)}^2
\dd u\right)^{1/2}\right\|_{L^m(\Omega)} .
\]
We add and subtract $\Psi(t)$ only inside the resulting
square function, so no anticipating integrand is introduced.
Using the triangle inequality, the contractivity of $\Pi_n$
and its commutation with $S(t-u)$ and fractional powers of $A$,
together with \eqref{sem} and Minkowski's inequality in
$L^{m/2}(\Omega)$ for the difference term, we bound the
right-hand side by $C(I_1+I_2)$, where
\[
I_1=\Bigl(\int_0^t (t-u)^{-\beta}\norm{\Psi(u)-\Psi(t)}_{m;\HS(U_0,H)}^2\dd u\Bigr)^{1/2},\quad
I_2=\Bigl\|\Bigl(\int_0^t\norm{A^{1/2}S(t-u)A^{\sigma/2}\Psi(t)}_{\HS(U_0,H)}^2\dd u\Bigr)^{1/2}\Bigr\|_{L^m(\Omega)}.
\]
Expanding the Hilbert--Schmidt norm in an orthonormal
basis of $U_0$ and applying \eqref{sem} yields
$I_2\le 2^{-1/2}
\norm{\Psi(t)}_{m;\HS(U_0,\V^\sigma)}$.
For $I_1$, Assumption~\ref{ass:diff}(i), \eqref{base}
and the substitution $u=tv$ give
\[
I_1^2\le CK_m^2t^{\theta-\sigma}
+CD_\sigma^2t^{\rho-\sigma}
\int_0^1(1-v)^{\theta-\beta}v^{\rho-\theta}\dd v .
\]
Here $\theta-\beta>-1$ and
$\rho-\theta\ge-\theta>-1$, even when $\mu=0$,
so the integral converges. Since $\theta>\sigma$ and $\rho-\sigma=-(\sigma-\mu)^+$, the diffusion bound in
\eqref{rem} now gives $I_1+I_2\le C(K_m+t^{-(\sigma-\mu)^+/2}D_\sigma)$,
uniformly in $n$.
Monotone convergence of
$\norm{A^{\beta/2}\Pi_n W_\Psi(t)}_H^m$
as $n\to\infty$, together with the drift estimate,
proves \eqref{rem}. Adding $S(t)X_0$ and using \eqref{sem} gives \eqref{spat},
since $t^{-(\sigma-\mu)^+/2}D_\sigma
\le Ct^{-(\beta-\mu)^+/2}D_\beta$. When $\beta=1$, we have $\sigma=0$, so \eqref{diff}
follows from Assumption~\ref{ass:diff}(i).
Restarting \eqref{mild} at $s$ and using \eqref{sem},
\eqref{Hbound}, \eqref{mom}, the linear growth of $G$, and the
BDG inequality, we obtain
$\norm{X(t)-X(s)}_{m;H}
\le C\sqrt{t-s}(\norm{X(s)}_{m;V}+K_m)$.
Applying \eqref{spat} with $\beta=1$ yields \eqref{inc}.

\step{The spectral criterion}
For $t>0$, $\Pi_n X(t)\to X(t)$ in
$L^m(\Omega;\V^\beta)$ by \eqref{spat} and dominated
convergence. Since $\Pi_n:H\to\V^\beta$ is bounded for
each $n$, \eqref{Hbound} and path continuity imply that
$t\mapsto\Pi_n X(t)$ is continuous in this space.
Thus $X$ is strongly measurable on $(0,T)$ with values
in $L^m(\Omega;\V^\beta)$, and likewise for
$S(\cdot)X_0$ and $\mathcal R$.
Since $(\sigma-\mu)^+<1$, \eqref{rem} gives
$\mathcal R\in L^2(0,T;L^m(\Omega;\V^\beta))$.
It remains to test $S(t)X_0$. Orthogonality of the spectral bands and Minkowski's
inequality in $L^{m/2}(\Omega)$ yield
\[
\norm{S(t)X_0}_{m;\V^\beta}^2
\le 2^\beta\sum_j
2^{j\beta}e^{-2t2^j}\norm{P_jX_0}_{m;H}^2 .
\]
Integrating over $(0,T)$ and applying Tonelli's theorem
gives the upper bound
$2^{\beta-1}\sum_j2^{j\sigma}\norm{P_jX_0}_{m;H}^2$.
Conversely, for $t\in(2^{-j-1},2^{-j}]$ with
$2^{-j}\le T$, the $j$th band alone gives
$\norm{S(t)X_0}_{m;\V^\beta}^2
\ge e^{-4}2^{j\beta}\norm{P_jX_0}_{m;H}^2$.
Integrating over these disjoint intervals of length
$2^{-j-1}$ and summing yields
\[
\frac{e^{-4}}{2}
\sum_{\{j:\,2^{-j}\le T\}}
2^{j\sigma}\norm{P_jX_0}_{m;H}^2
\le \int_0^T\norm{S(t)X_0}_{m;\V^\beta}^2\dd t .
\]
Since $\inf\operatorname{spec}(A)>0$, only finitely
many nonzero low-frequency bands remain, each finite
by $\norm{P_jX_0}_{m;H}\le\norm{X_0}_{m;H}$.
This proves \eqref{crit}. For $\mu>\sigma$, integrating the square of \eqref{spat}
gives $X\in L^2(0,T;L^m(\Omega;\V^\beta))$, so the
series in \eqref{crit} converges.
At $\mu=\sigma$, applying \eqref{sem} pathwise to
$A^{\sigma/2}X_0$ gives
$\int_0^T\norm{S(t)X_0}_{\V^\beta}^2\dd t
\le\tfrac12\norm{X_0}_{\V^\sigma}^2$.
Taking the $L^{m/2}(\Omega)$ norm and using Minkowski's
inequality
$\norm{\mathcal R}_{L^m(\Omega;L^2(0,T;\V^\beta))}
\le\norm{\mathcal R}_{L^2(0,T;L^m(\Omega;\V^\beta))}$
yields $X\in L^m(\Omega;L^2(0,T;\V^\beta))$. Moreover, for $\mu=\sigma$ with $m=2$ or deterministic $X_0$,
\[
\sum_j2^{j\sigma}\norm{P_jX_0}_{m;H}^2
=\E\sum_j2^{j\sigma}\norm{P_jX_0}_H^2
\le\E\norm{X_0}_{\V^\sigma}^2<\infty .
\]

For the counterexample, take $A=-\Delta_D$ on $(0,1)$, $F(v)=v-v^k$ pointwise and $G=0$.
Set $e_n(x)=\sqrt2\sin(2^n\pi x)$ and
$\lambda_n=\pi^2 4^n$, $n\ge1$.
On a product space let $N$ be $\F_0$-measurable,
independent of $W$, with
$\PP(N=n)=p_n=c_0/(n\log^2(n+1))$, where
$c_0^{-1}=\sum_{n\ge1}(n\log^2(n+1))^{-1}<\infty$.
Then $X_0=\lambda_N^{-\sigma/2}e_N$ belongs to
$L^\infty(\Omega;E\cap\V^\sigma)$ since
$\norm{X_0}_E\le\sqrt2$ and $\norm{X_0}_{\V^\sigma}=1$ a.s.
As $8<\pi^2<16$, the eigenvalues $\lambda_n$ lie in distinct
bands $j_n=2n+3$.
Thus $P_{j_n}X_0=\ind_{\{N=n\}}X_0$ and
$2^{j_n\sigma}\norm{P_{j_n}X_0}_{m;H}^2
=(8/\pi^2)^\sigma p_n^{2/m}$.
For every $m>2$,
$np_n^{2/m}=c_0^{2/m}n^{1-2/m}(\log(n+1))^{-4/m}\to\infty$.
Hence the series in \eqref{crit} diverges by comparison
with $\sum_{n\ge1}1/n$.\nobreak\hfill$\square$

\begin{remark}[Sharpness of the spatial and temporal weights]
With $A,F,G$ and the eigenpairs as above, set
$X_0^{(n)}=\lambda_n^{-\mu/2}e_n$ and
$s_n=\lambda_n^{-1}$, with $2s_n\le T$ for large $n$.
Denote the corresponding solution and remainder by
$X^{(n)}$ and $\mathcal R^{(n)}$.
The data are uniformly bounded in $E\cap\V^\mu$.
Since the initial data are deterministic and $G=0$,
the solutions are deterministic, and \eqref{mom} and
\eqref{sem} give
$\norm{\mathcal R^{(n)}(t)}_{\V^j}\le Ct^{1-j/2}$
for $j\in\{0,\beta\}$, uniformly in $n$.
Using $S(s_n)e_n=e^{-1}e_n$ and the reverse triangle
inequality, we obtain, as $n\to\infty$,
\begin{align*}
s_n^{(\beta-\mu)/2}\norm{X^{(n)}(s_n)}_{\V^\beta}
&\longrightarrow e^{-1} &&(\mu<\beta),\\
s_n^{-\mu/2}\norm{X^{(n)}(2s_n)-X^{(n)}(s_n)}_H
&\longrightarrow e^{-1}-e^{-2} &&(\mu<1).
\end{align*}
Indeed, both normalized remainder contributions are
$O(s_n^{1-\mu/2})$, which tends to zero in the
indicated ranges since $\mu<2$.
Since $s_n^{\mu/2}=(2s_n-s_n)^{1/2}s_n^{-(1-\mu)/2}$,
the singular weights in \eqref{spat} and \eqref{inc}
are sharp uniformly over bounded sets of initial data
in the indicated ranges, with the increment exponent
$1/2$ fixed.
\end{remark}

\paragraph{Funding} The second author received financial support from the University Grants Commission (UGC), New Delhi, India, (Award / Ref. No. 241610142966).

\end{document}